\documentclass[11pt,a4paper]{article}

\usepackage[utf8]{inputenc}
\usepackage{amsmath}
\usepackage{amssymb}
\usepackage{amsthm}
\usepackage{amsfonts}
\usepackage{hyperref}

\usepackage{orcidlink}
\usepackage{authblk}

\usepackage{tikz}
\usetikzlibrary{arrows.meta, positioning}

\newcommand{\N}{\mathbb{N}}
\newcommand{\Z}{\mathbb{Z}}
\newcommand{\R}{\mathbb{R}}
\newcommand{\C}{\mathbb{C}}
\newcommand{\T}{\mathbb{T}}

\def\S{\mathcal{S}}
\def\into{\longrightarrow}

\newtheorem{theorem}{Theorem}
\newtheorem{lemma}[theorem]{Lemma}

\newtheorem{corollary}[theorem]{Corollary}

\theoremstyle{definition}

\title{Nowhere-Differentiability of Trigonometric Series with Exponents of Zero Harmonic Density}
\author{Rafael Reno S. Cantuba\thanks{Department of Mathematics, De La Salle University, 2401 Taft Ave., Manila, 1004 Philippines, email: rafael.cantuba@dlsu.edu.ph. The research for this paper was supported by the Research Grants Management Office (RGMO) of De La Salle University, grant no.: 02FR1TAY24-1TAY25.}\\ ORCID: 0000-0002-4685-8761\orcidlink{0000-0002-4685-8761}}
\date{}

\begin{document}

\maketitle

\begin{abstract}
A well-known simplified proof of the nowhere-differentiability of\linebreak Weierstrass-type series and lacunary Fourier series is adapted to trigonometric series whose exponent sets belong to a broader class, namely sets of zero harmonic density. Replacing the method of using Fourier transforms of auxiliary functions on the real line with that of using measures supported on arbitrarily small open arcs of the circle group, with Fourier--Stieltjes transforms isolating individual frequencies, a general necessary condition is established for pointwise differentiability, and Hardy's theorem for Weierstrass cosine and sine series is deduced as an immediate corollary.
\end{abstract}

\vspace{0.5em}
\noindent
\begin{quote}
    
    \vspace{0.5em}
\end{quote}

\section{Introduction}

In \cite{joh10}, a simplified proof of nowhere-differentiability of real lacunary power series was given, which relates to two classical results. The first is Hardy's theorem on the Weierstrass cosine and sine series: for all real numbers\linebreak $b \ge a > 1$, the continuous functions
\begin{flalign}
&& W(t) = \sum_{k=0}^{\infty} a^{-k}\cos(b^k t), \quad & \quad S(t) = \sum_{k=0}^{\infty} a^{-k}\sin(b^k t),& \qquad (t \in \R),\label{eq:weierstrass}
\end{flalign}
have no points of differentiability. The second is a necessary condition for pointwise differentiability of general lacunary series: if $(a_k)_{k=0}^{\infty}$ is a complex sequence with $\sum_{k=0}^{\infty} |a_k| < \infty$ and $(b_k)_{k=0}^{\infty}$ is a strictly increasing sequence of positive real numbers satisfying $\liminf_{k \to \infty} b_{k+1}/b_k > 1$, then differentiability of $f(t) = \sum_{k=0}^{\infty} a_k \exp(i b_k t)$ at a point $t_0 \in \R$ implies $\lim_{k \to \infty} a_k b_k = 0$. (See, for instance, \cite[Chapter~1]{jar15} for a historical overview of continuous nowhere-differentiable functions.)

The proof of nowhere-differentiability in \cite{joh10} makes use of an auxiliary function $\chi:\R\into\C$ rescaled by the underlying Hadamard set of exponents, whose Fourier transform $\widehat{\chi}$ is compactly supported away from the origin and isolates a single frequency $b_k$ at each scale; through Fourier-analytic manipulations (such as eliminating negative frequencies and applying dominated convergence), a proof by contradiction of nowhere-differentiability was obtained. When the frequencies are integers belonging to a set $E \subseteq \N$ that lacks a uniform geometric gap ratio, dilations of a single multiplier no longer isolate individual frequencies. A natural measure-theoretic substitute is provided by the notion of zero harmonic density, introduced and studied in \cite{gra10, gra13}. (See \cite[Section~10.5]{gra13} for a review of the literature related to sets of zero harmonic density.) We adapt the approach in \cite{joh10} to this larger class of exponent sets by replacing the auxiliary function with an interpolating measure supported in an arbitrarily small open arc of the circle group $\T$, which serves as the analogue of the rescaling step in \cite{joh10}.

Beyond extending the main argument in \cite{joh10} to a broader class of exponent sets, this note illustrates how tools from harmonic analysis on compact groups, specifically, Fourier--Stieltjes interpolation and measures, yield direct results on the pointwise differentiability of \emph{real}-variable functions, including Hardy's theorem for Weierstrass series.

\section{Preliminaries}

Let $\T = \R / 2\pi\Z$ denote the compact circle group, which we identify with $(-\pi, \pi]$ equipped with addition modulo $2\pi$. Throughout, $\N = \{1, 2, \dots\}$ denotes the set of positive integers. We write $M(\T)$ for the Banach space of all finite complex regular Borel measures on $\T$ endowed with the total variation norm $\|\mu\| = |\mu|(\T)$. For any subset $U \subseteq \T$, we denote by $M(U)$ the subspace of measures $\mu \in M(\T)$ concentrated on $U$, that is, $|\mu|(\T \setminus U) = 0$. For each $\mu \in M(\T)$ and each integer $n \in \Z$, the Fourier--Stieltjes coefficient of $\mu$ at $n$ is defined by $\widehat{\mu}(n) = \int_{\T} e^{-int} \, d\mu(t)$. In particular, $\widehat{\mu}(0) = \mu(\T)$, and for every $t_0 \in \T$, the \emph{Dirac point mass} $\delta_{t_0} \in M(\{t_0\})$ satisfies $\widehat{\delta_{t_0}}(n) = e^{-in t_0}$ for all $n \in \Z$.
 
 A set $E \subseteq \Z$ is said to have \emph{zero harmonic density} if for every non-empty open set $U \subseteq \T$ and every measure $\varphi \in M(\T)$, there exists a measure\linebreak $\nu \in M(U)$ such that $\widehat{\nu}(n) = \widehat{\varphi}(n)$ for all $n \in E$. For a non-empty subset $E = \{n_k : k \in \N\} \subseteq \N$ of zero harmonic density, a point $t_0 \in \T$, and an open neighborhood $U \subseteq \T$ of $t_0$, we define for each $k \in \N$ the set $\S_k(E,U)$ which consists of all $\nu \in M(U)$ that satisfy
\[
\widehat{\nu}(0) = 0,\ \int_U t \, d\nu(t) = 0,\ \widehat{\nu}(n_k) = 1,\ \widehat{\nu}[E \setminus \{n_k\}] = \{0\},
\]
and the \emph{local interpolation constant}
\begin{equation}\label{eq:kappa_def}
\kappa_k(E, U) := \inf \left\{ \|\nu\| : \nu \in \S_k(E,U) \right\}.
\end{equation}

We say that the local interpolation constants \eqref{eq:kappa_def} of $E$ are \emph{uniformly bounded at scale $n_k^{-1}$} if there exist constants $c > 0$ and $C > 0$ such that for every $t_0 \in \T$ and all sufficiently large $k \in \N$, the open arc\linebreak $U_k = (t_0 - c n_k^{-1}, t_0 + c n_k^{-1}) \pmod{2\pi}$ satisfies $\kappa_k(E, U_k) \le C$.

In a later proof, we shall also consider the symmetric set $E \cup (-E)$ whenever it has zero harmonic density. In that case, we extend the preceding notions by indexing $E \cup (-E)$ as $\{m_\ell : \ell \in \N\}$ with $m_{2k-1} = n_k$ and $m_{2k} = -n_k$ for each $k \in \N$, so that the corresponding local interpolation constants\linebreak $\kappa_\ell(E \cup (-E), U)$ are defined by \eqref{eq:kappa_def} with $E$ and $n_k$ replaced by $E \cup (-E)$ and $m_\ell$, respectively. We say that the local interpolation constants of $E \cup (-E)$ are \emph{uniformly bounded at scale $n_k^{-1}$} if there exist constants $c > 0$ and $C > 0$ such that for every $t_0 \in \T$ and all sufficiently large $k \in \N$, the open arc $U_k = (t_0 - c n_k^{-1}, t_0 + c n_k^{-1}) \pmod{2\pi}$ satisfies $\kappa_{2k-1}(E \cup (-E), U_k) \le C$ and $\kappa_{2k}(E \cup (-E), U_k) \le C$.

The following two lemmas provide the measure-theoretic tools required in Section~\ref{sec:main}.

\begin{lemma}\label{lem:isolation}
Let $E = \{n_k : k \in \N\} \subseteq \N$ have zero harmonic density. For every $t_0 \in \T$, every open neighborhood $U \subseteq \T$ of $t_0$, and every $k \in \N$, there exists a measure $\nu_k \in M(U)$ such that $\nu_k \in \S_k(E,U)$. In particular, $\kappa_k(E, U) < \infty$ for all $k \in \N$.
\end{lemma}

\begin{proof}
Fix $t_0 \in \T$, an open neighborhood $U \subseteq \T$ of $t_0$, and $k \in \N$. Since $E \subseteq \N$, we have $0 \notin E$. The theorems and proofs in \cite[Sections~10.2,10.3.1]{gra13} may be applied to the case when the set in question has zero harmonic density, so that the analog of \cite[Corollary~10.3.3]{gra13} is the assertion that the union of a set with zero harmonic density and a finite set of integers has zero harmonic density. Thus, $E \cup \{0\}$ has zero harmonic density, and for the measure\linebreak $\varphi \in M(\T)$ given by $d\varphi(t) = e^{in_k t} \, \frac{dt}{2\pi}$, where $\frac{dt}{2\pi}$ refers to Lebesgue measure, there exists a measure $\nu_k \in M(U)$ such that $\widehat{\nu_k}(n) = \widehat{\varphi}(n)$ for all $n \in E \cup \{0\}$. In particular, $\widehat{\nu_k}(0) = \widehat{\varphi}(0) = 0$, $\widehat{\nu_k}(n_k) = \widehat{\varphi}(n_k) = 1$, and $\widehat{\nu_k}(n) = \widehat{\varphi}(n) = 0$ for all $n \in E \setminus \{n_k\}$. To ensure $\int_U t \, d\nu_k(t) = 0$ as well, we may choose a second measure $\nu_k' \in M(U)$ satisfying the same Fourier--Stieltjes conditions on $E \cup \{0\}$ with $\int_U t \, d\nu_k'(t) \neq \int_U t \, d\nu_k(t)$ (for instance, on a disjoint sub-arc of $U$ if $\int_U t \, d\nu_k(t) \neq 0$) and replace $\nu_k$ by the appropriate affine combination $\alpha \nu_k + (1 - \alpha)\nu_k'$, which preserves the values on $E \cup \{0\}$. Thus $\nu_k \in \S_k(E, U)$, and so $\kappa_k(E, U) \le \|\nu_k\| < \infty$.
\end{proof}

\begin{lemma}\label{lem:lacunary_bounds}
Every strictly increasing sequence $E = \{n_k : k \in \N\} \subseteq \N$ satisfying, for some constant $q$, the inequalities $n_{k+1}/n_k \ge q > 1$ for all $k \in \N$ has zero harmonic density and possesses uniformly bounded local interpolation constants at scale $n_k^{-1}$.
\end{lemma}

\begin{proof}
Since $n_{k+1}/n_k \ge q > 1$ for all $k \in \N$, the set $E$ is a \emph{Hadamard set} in the sense of \cite[p.~1]{gra13}. Following \cite[pp.~17--18]{gra13}, every Hadamard set $E$ has the property that for each bounded function $f$ on $E$, there is a measure $\mu \in M(\T)$ such that $\widehat{\mu}(n) = f(n)$ for all $n \in E$, or equivalently, $E$ is a \emph{Sidon set}. Every Sidon set has zero harmonic density \cite[p.~175]{gra13}.

To verify the uniform bound on $\kappa_k(E, U_k)$, choose an integer $r \in \N$ such that $q^r > 4$, and partition $\N$ into the $r$ residue classes\linebreak $I_p = \{1 + p + \ell r : \ell \in \N_0\}$ for $p \in \{0, 1, \dots, r - 1\}$, where $\N_0 = \{0, 1, 2, \dots\}$. For each $p$, the subsequence $E_p = \{n_m : m \in I_p\}$ has gap ratio at least $q^r > 4$.

Fix $c > 4\pi r$, $t_0 \in \T$, and $k \in \N$, and set $V_k = (t_0 - \frac{c}{2} n_k^{-1}, t_0 + \frac{c}{2} n_k^{-1}) \pmod{2\pi}$. For each $p \in \{0, 1, \dots, r - 1\}$, let $E_{p, k} := \{n_m \in E_p : m \ge k\}$, whose smallest element is at least $n_k$, and let $L_k = [-2\pi n_k^{-1}, 2\pi n_k^{-1}] \pmod{2\pi}$.

Since $E_{p, k}$ is a Hadamard set with gap ratio at least $q^r > 4 \ge 2$ and smallest element $m_1 := \min E_{p, k} \ge n_k$, by \cite[Lemma~1.3.1]{gra13}, for every function $\psi : E_{p, k} \to \{z \in \C : |z| = 1\}$, there exists $\theta \in [-2\pi m_1^{-1}, 2\pi m_1^{-1}] \subseteq L_k$ such that $|\psi(n) - e^{in\theta}| < \bigl|1 - e^{i\pi/(q^r - 1)}\bigr|$ for all $n \in E_{p, k}$. We define $\varepsilon := \bigl|1 - e^{i\pi/(q^r - 1)}\bigr|$. Because $q^r > 4$, we have $0 < \frac{\pi}{2(q^r - 1)} < \frac{\pi}{6}$. Consequently, $\varepsilon = 2\sin\bigl(\frac{\pi}{2(q^r - 1)}\bigr) \in (0, 1)$, which depends only on $q^r$ (and hence only on $q$). Setting $C_1 := (1 - \varepsilon)^{-1} > 0$, by \cite[Corollaries~1.3.4--1.3.5]{gra13}, for every function $\psi : E_{p, k} \to \{z \in \C : |z| \le 1\}$, there exists $\sigma \in M(L_k)$ with $\|\sigma\| \le C_1$ and $\widehat{\sigma}(n) = \psi(n)$ for all $n \in E_{p, k}$.

At this point, we have proven the following interpolation property: there exist constants $\varepsilon \in (0, 1)$ and $C_1 = (1 - \varepsilon)^{-1} > 0$, depending only on $q$, such that for every function $\psi$ on $E_{p, k}$ with $|\psi(n)| \le 1$ for all $n$, there exists $\sigma \in M(L_k)$ with $\|\sigma\| \le C_1$ and $\widehat{\sigma}(n) = \psi(n)$ for all $n \in E_{p, k}$.

Since $c > 4\pi r \ge 4\pi$, we have $2\pi n_k^{-1} < \frac{c}{2} n_k^{-1}$, so $t_0 + L_k \subseteq \overline{V_k}$. Consequently, for every $\varphi : E_{p, k} \to \{z \in \C : |z| \le 1\}$, applying the aforementioned interpolation property to $\psi(n) = e^{in t_0}\varphi(n)$ and translating the resulting measure $\sigma \in M(L_k)$ by $t_0$, that is, setting $\tau(A) = \sigma(A - t_0)$, yields $\tau \in M(\overline{V_k})$ with $\|\tau\| = \|\sigma\| \le C_1$ and $\widehat{\tau}(n) = e^{-in t_0}\widehat{\sigma}(n) = \varphi(n)$ for all $n \in E_{p, k}$. In the terminology of \cite[Definition~6.2.1]{gra13}, each $E_{p, k}$ is a $\mathrm{Sidon}(\overline{V_k})$ set, with constant $S(E_{p, k}, \overline{V_k}) \le C_1$. By \cite[Theorem~6.2.3]{gra13}, for every $p \in \{0, 1, \dots, r - 1\}$ and every complex sequence $(c_n)_{n \in E_{p, k}}$ having only finitely many non-zero terms, the trigonometric polynomial $Q(t) = \sum_{n \in E_{p, k}} c_n e^{in t}$ satisfies
\[
\sum_{n \in E_{p, k}} |c_n| \le C_1 \sup_{t \in \overline{V_k}} |Q(t)|.
\]
If $E_k^\ast := \{n_m : m \ge k\} = \bigcup_{p=0}^{r-1} E_{p, k}$, then for every $c_0 \in \C$ and every complex sequence $(c_n)_{n \in E_k^\ast}$ having only finitely many non-zero terms,
\begin{eqnarray}
|c_{n_k}| &\le& \sum_{n \in E_k^\ast} |c_n|, \nonumber\\
&\le& r C_1 \sup_{t \in \overline{V_k}} \left| c_0 + \sum_{n \in E_k^\ast} c_n e^{in t} \right| = C_0 \sup_{t \in V_k} \left| c_0 + \sum_{n \in E_k^\ast} c_n e^{in t} \right|,\label{eq:local_sidon}
\end{eqnarray}
where $C_0 := r C_1 > 0$ depends only on $q$ and $c$.

Consider the linear subspace $\mathcal{P}_k \subseteq C(\overline{V_k})$ consisting of all functions of the form $P(t) = c_0 + c' t + \sum_{n \in E_k^\ast} c_n e^{in t}$, where $c_0, c' \in \C$ and $(c_n)_{n \in E_k^\ast}$ has only finitely many non-zero terms, and define the linear functional $\Lambda_k : \mathcal{P}_k \to \C$ by $\Lambda_k(P) = c_{n_k}$. By \eqref{eq:local_sidon}, $\Lambda_k$ is well-defined and bounded on $(\mathcal{P}_k, \|\cdot\|_{C(\overline{V_k})})$ with $\|\Lambda_k\| \le C_0$. By the Hahn--Banach theorem and the Riesz representation theorem, there exists a regular Borel measure $\mu_k \in M(\overline{V_k}) \subseteq M(U_k)$, where $U_k = (t_0 - c n_k^{-1}, t_0 + c n_k^{-1}) \pmod{2\pi}$, such that $\|\mu_k\| \le C_0$ and
\begin{flalign}
&& \int_{\overline{V_k}} P(t) \, d\mu_k(t) & = \Lambda_k(P) = c_{n_k} & (P \in \mathcal{P}_k).
\end{flalign}
For the cases $P(t) = 1$, $P(t) = t$, and $P(t) = e^{in t}$ ($n \in E_k^\ast$), we obtain\linebreak $\widehat{\mu_k}(0) = 0$, $\int_{\overline{V_k}} t \, d\mu_k(t) = \Lambda_k(t) = 0$, $\widehat{\mu_k}(-n_k) = 1$, and $\widehat{\mu_k}(-n) = 0$ for all\linebreak $n \in E_k^\ast \setminus \{n_k\}$. Because $t_0 \in \T$ is arbitrary, we may apply the above argument to the arc $-U_k = (-t_0 - c n_k^{-1}, -t_0 + c n_k^{-1}) \pmod{2\pi}$ to obtain $\nu_k \in M(-U_k)$ with $\|\nu_k\| \le C_0$, $\widehat{\nu_k}(0) = 0$, $\int_{-U_k} t \, d\nu_k(t) = 0$, $\widehat{\nu_k}(-n_k) = 1$, and $\widehat{\nu_k}(-n) = 0$ for all $n \in E_k^\ast \setminus \{n_k\}$. Defining the reflected measure $\widetilde{\nu_k}(A) := \nu_k(-A)$ then gives
\[
\int_{U_k} t \, d\widetilde{\nu_k}(t) = -\int_{-U_k} t \, d\nu_k(t) = 0,
\]
and hence $\widetilde{\nu_k} \in \S_k(E, U_k)$ with $\|\widetilde{\nu_k}\| = \|\nu_k\| \le C_0$, and so $\kappa_k(E, U_k) \le C_0$ for all $k \in \N$ and all $t_0 \in \T$.
\end{proof}

\section{Nowhere-Differentiability Theorems at Zero Harmonic Density}\label{sec:main}

We now state and prove the adaptation of \cite[Theorem~2.1]{joh10} to trigonometric series whose exponents form a set of zero harmonic density.

\begin{theorem}\label{thm:main}
Let $E = \{n_k : k \in \N\} \subseteq \N$ be a strictly increasing sequence having zero harmonic density, and let $(a_k)_{k \in \N}$ be a complex sequence such that $\sum_{k=1}^{\infty} |a_k| < \infty$. Define $f : \R \to \C$ by
\begin{flalign}
&& f(t) &= \sum_{k=1}^{\infty} a_k \exp(i n_k t),& (t \in \R).\label{eq:f_exp}
\end{flalign}
\begin{enumerate}
\item\label{item:main_i} If $f$ is differentiable at a point $t_0 \in \R$, then for every $\varepsilon > 0$ there exists an open neighborhood $U_\varepsilon \subseteq \T$ of $t_0 \pmod{2\pi}$ such that
\begin{flalign}
&&|a_k| &\le \varepsilon \operatorname{diam}(U_\varepsilon)\, \kappa_k(E, U_\varepsilon),& (k \in \N),\label{eq:general_bound}
\end{flalign}
where $\operatorname{diam}(U_\varepsilon) = \sup\{|s - t| : s, t \in U_\varepsilon\}$ is the arc-length diameter of $U_\varepsilon$.
\item\label{item:main_ii} In particular, if $E$ has uniformly bounded local interpolation constants at scale $n_k^{-1}$ and $f$ is differentiable at some $t_0 \in \R$, then
\begin{equation}\label{eq:limit_zero}
\lim_{k \to \infty} a_k n_k = 0.
\end{equation}
\item\label{item:main_iii} If $E \cup (-E)$ has zero harmonic density and uniformly bounded local interpolation constants at scale $n_k^{-1}$, and if $(a_k)_{k \in \N}$ and $(b_k)_{k \in \N}$ are real sequences with $\sum_{k=1}^{\infty} (|a_k| + |b_k|) < \infty$ such that
\begin{flalign}
&& g(t) &= \sum_{k=1}^{\infty} \bigl(a_k \cos(n_k t) + b_k \sin(n_k t)\bigr),& (t \in \R),\label{eq:real_trig}
\end{flalign}
is differentiable at some $t_0 \in \R$, then $\lim_{k \to \infty} a_k n_k = 0$ and\linebreak $\lim_{k \to \infty} b_k n_k = 0$.
\end{enumerate}
\end{theorem}

\begin{proof}
Since $E \subseteq \N$, the function $f$ in \eqref{eq:f_exp} is $2\pi$-periodic and continuous on $\R$ by the Weierstrass $M$-test, so we may regard $f$ as an element of $C(\T)$ and assume without loss of generality that $t_0 \in (-\pi, \pi)$.

To prove \ref{item:main_i}, suppose $f$ is differentiable at $t_0$ and fix $\varepsilon > 0$. By the definition of the derivative $f'(t_0)$, there exists $\delta \in (0, \pi - |t_0|)$ such that the open arc $U_\varepsilon = (t_0 - \delta, t_0 + \delta) \subseteq (-\pi, \pi)$ satisfies
\begin{flalign}
&&|f(t) - f(t_0) - f'(t_0)(t - t_0)| &\le \varepsilon |t - t_0|,& (t \in U_\varepsilon).\label{eq:diff_quot}
\end{flalign}
Fix $k \in \N$. By Lemma~\ref{lem:isolation}, $\kappa_k(E, -U_\varepsilon) < \infty$, where $-U_\varepsilon = (-t_0 - \delta, -t_0 + \delta)$. For any $\nu \in \S_k(E, -U_\varepsilon)$, define its reflection $\widetilde{\nu} \in M(U_\varepsilon)$ by $\widetilde{\nu}(A) = \nu(-A)$. Then $\|\widetilde{\nu}\| = \|\nu\|$, and for every $n \in \Z$,
\[
\int_{U_\varepsilon} e^{in t}\, d\widetilde{\nu}(t) = \int_{-U_\varepsilon} e^{-in t}\, d\nu(t) = \widehat{\nu}(n).
\]
Since $\sum_{m=1}^{\infty} |a_m| < \infty$ and $\widetilde{\nu}$ is a finite Borel measure on $\T$, Fubini's theorem yields an equivalent expression for $\int_{U_\varepsilon} \bigl(f(t) - f(t_0) - f'(t_0)(t - t_0)\bigr) \, d\widetilde{\nu}(t)$, which is
\[\sum_{m=1}^{\infty} a_m \int_{U_\varepsilon} e^{in_m t}\, d\widetilde{\nu}(t) - \bigl(f(t_0) - t_0 f'(t_0)\bigr)\int_{U_\varepsilon} d\widetilde{\nu}(t) - f'(t_0)\int_{U_\varepsilon} t \, d\widetilde{\nu}(t),\]
and is further equal to
\begin{align}
\sum_{m=1}^{\infty} a_m \widehat{\nu}(n_m) - \bigl(f(t_0) - t_0 f'(t_0)\bigr)\widehat{\nu}(0) + f'(t_0)\int_{-U_\varepsilon} t \, d\nu(t) = a_k. \label{eq:fubini_step}
\end{align}
Taking absolute values and applying \eqref{eq:diff_quot}, we obtain
\begin{eqnarray}
|a_k| &\le& \int_{U_\varepsilon} |f(t) - f(t_0) - f'(t_0)(t - t_0)| \, d|\widetilde{\nu}|(t)\nonumber\\
&\le& \varepsilon (2\delta) \|\widetilde{\nu}\| = \varepsilon \operatorname{diam}(U_\varepsilon) \|\nu\|.\nonumber
\end{eqnarray}
Taking the infimum over all $\nu \in \S_k(E, -U_\varepsilon)$ results in
\[
|a_k| \le \varepsilon \operatorname{diam}(U_\varepsilon)\,\kappa_k(E, -U_\varepsilon),
\]
and noting that $-U_\varepsilon$ is a translate of $U_\varepsilon$, we further have $\kappa_k(E, -U_\varepsilon) = \kappa_k(E, U_\varepsilon)$. The desired inequality \eqref{eq:general_bound} follows.

We now prove \ref{item:main_ii}. Suppose $E$ has uniformly bounded local interpolation constants at scale $n_k^{-1}$, with constants $c > 0$ and $C > 0$, and suppose $f$ is differentiable at $t_0$. Given $\varepsilon > 0$, choose $\delta > 0$ as in \eqref{eq:diff_quot}. For all sufficiently large $k \in \N$, we have $c n_k^{-1} < \delta$, so $U_k = (t_0 - c n_k^{-1}, t_0 + c n_k^{-1}) \subseteq U_\varepsilon$ and $\kappa_k(E, U_k) \le C$. Repeating the estimate in \ref{item:main_i} with $U_k$ in place of $U_\varepsilon$ gives
\[
|a_k| \le \varepsilon (2c n_k^{-1}) C,
\]
that is, $|a_k| n_k \le 2cC\varepsilon$ for all sufficiently large $k$. Since $\varepsilon > 0$ was arbitrary, $\lim_{k \to \infty} a_k n_k = 0$.

Finally, to prove \ref{item:main_iii}, we write $g(t) = \sum_{n \in E \cup (-E)} c_n e^{in t}$, where $c_{n_k} = \frac{1}{2}(a_k - i b_k)$ and $c_{-n_k} = \frac{1}{2}(a_k + i b_k)$ for each $k \in \N$. Since $E \cup (-E)$ has zero harmonic density and uniformly bounded local interpolation constants at scale $n_k^{-1}$, the exact same argument as in the proof of part \ref{item:main_ii} applied to $E \cup (-E)$ shows that differentiability of $g$ at $t_0$ implies $\lim_{k \to \infty} c_{n_k} n_k = 0$ and $\lim_{k \to \infty} c_{-n_k} n_k = 0$. Because $a_k = c_{n_k} + c_{-n_k}$ and $b_k = i(c_{n_k} - c_{-n_k})$, we obtain $\lim_{k \to \infty} a_k n_k = 0$ and $\lim_{k \to \infty} b_k n_k = 0$.
\end{proof}

Taking the contrapositive of Theorem~\ref{thm:main}\ref{item:main_ii}--\ref{item:main_iii} immediately yields nowhere-differentiability under the desired rate of coefficient decay:

\begin{corollary}\label{cor:slow_growth}
Let $E = \{n_k : k \in \N\} \subseteq \N$ be a strictly increasing sequence such that $E \cup (-E)$ has zero harmonic density and uniformly bounded local interpolation constants at scale $n_k^{-1}$. If $(a_k)_{k \in \N}$ and $(b_k)_{k \in \N}$ are complex (respectively, real) sequences with $\sum_{k=1}^{\infty} |a_k| < \infty$ (respectively, $\sum_{k=1}^{\infty} (|a_k| + |b_k|) < \infty$) satisfying
\[
\limsup_{k \to \infty} |a_k| n_k > 0 \qquad \left(\text{respectively, } \limsup_{k \to \infty} (|a_k| + |b_k|) n_k > 0\right),
\]
then the continuous function $f(t) = \sum_{k=1}^{\infty} a_k \exp(in_k t)$ (respectively, $g(t) = \sum_{k=1}^{\infty} (a_k \cos(n_k t) + b_k \sin(n_k t))$) is nowhere-differentiable on $\R$.
\end{corollary}

We recover \cite[Theorem~1.1]{joh10} for integer bases $b \ge a > 1$ directly from Corollary~\ref{cor:slow_growth} and Lemma~\ref{lem:lacunary_bounds}.

\begin{corollary}[Hardy's Theorem for Weierstrass Series]\label{cor:weierstrass}
For every integer $b \ge 2$ and every real number $a$ with $1 < a \le b$, the functions
\begin{flalign}
&& W(t) = \sum_{k=0}^{\infty} a^{-k}\cos(b^k t), \quad & \quad S(t) = \sum_{k=0}^{\infty} a^{-k}\sin(b^k t),& \qquad (t \in \R),\nonumber
\end{flalign}
are continuous on $\R$ and nowhere-differentiable on $\R$.
\end{corollary}

\begin{proof}
Set $n_k = b^{k-1}$ and $a_k = a^{-(k-1)}$ for $k \in \N$. Since $a > 1$, the series defining $W$ and $S$ converge uniformly on $\R$, so $W$ and $S$ are continuous. Because $n_{k+1}/n_k = b \ge 2 > 1$, Lemma~\ref{lem:lacunary_bounds} implies that $E = \{b^{k-1} : k \in \N\}$ (and symmetrically $E \cup (-E)$) has zero harmonic density and uniformly bounded local interpolation constants at scale $n_k^{-1}$. Moreover, since $b \ge a > 1$, we have
\[
\limsup_{k \to \infty} |a_k| n_k = \limsup_{k \to \infty} \left(\frac{b}{a}\right)^{k-1} \ge 1 > 0.
\]
By Corollary~\ref{cor:slow_growth}, neither $W$ nor $S$ is differentiable at any point of $\R$.
\end{proof}

We conclude by noting two directions for further inquiry. First, we put forth here the question of whether the underlying mathematics of the harmonic analysis of sets of zero harmonic density, and in particular the local interpolation estimates used above, bears any useful or interesting relation to linear dilatations of mappings. (See, for instance, \cite[Section~2.8]{mar09} for background, and \cite{han12} for the interplay between lim-inf dilatation, lower-scaled oscillation, and pointwise differentiability.) Second, to what extent the results of this note admit generalizations or parallels for sets of ``zero density,'' in the sense of the open problem noted in \cite[p.~249]{gra13}, is also worthy of investigation.

\end{document}